\documentclass[12pt]{amsart} 
\usepackage{amssymb}
\usepackage{latexsym}
\usepackage{amsmath}
\usepackage{amsthm}
\usepackage{amsfonts}
\usepackage{soul}
\usepackage[usenames,dvipsnames]{xcolor}
\usepackage{doi}
\DeclareFontFamily{U}{mathx}{}
\DeclareFontShape{U}{mathx}{m}{n}{<-> mathx10}{}
\DeclareSymbolFont{mathx}{U}{mathx}{m}{n}
\DeclareMathAccent{\widecheck}{0}{mathx}{"71}
\usepackage{tikz-cd} 
\usepackage{datetime} 
\usepackage{ulem}  
\usepackage{cancel} 
\usepackage{lineno} 

\newtheorem{theorem}{Theorem}
\newtheorem*{nonumbertheorem}{Theorem}

\newtheorem{lemma}[theorem]{Lemma}
\newtheorem{corollary}[theorem]{Corollary}
\newtheorem{proposition}[theorem]{Proposition}

\theoremstyle{definition}
\newtheorem{definition}[theorem]{Definition}

\theoremstyle{remark}
\newtheorem{remark}[theorem]{Remark}

\numberwithin{equation}{section}
\numberwithin{theorem}{section}
\allowdisplaybreaks
\usepackage{color}

\newcommand{\R}{\mathbb R}

\newcommand{\C}{\mathbb C}
\newcommand{\T}{\mathbb T}

\newcommand{\rk}{\xrightarrow{k}}
\newcommand{\rkk}{\xrightarrow{k\to\infty}}
\newcommand{\tx}{T_{\mathrm{ex}}}
\newcommand{\wt}{\widecheck{T}}
\newcommand{\wtx}{\widecheck{T}_{\mathrm{ex}}}

\title
[Inversion of the finite Hilbert transform on $L^2(-1,1)$]
{Inversion of the finite Hilbert transform \\ on $L^2(-1,1)$}

\author[J. Carrillo-Alan\'{\i}s]{Javier Carrillo-Alan\'{\i}s}
\address{Facultad de Matem\'aticas,
Universidad de Sevilla, 
Calle Tarfia s/n,  Sevilla 41012, Spain}
\email{fcarrillo@us.es}

\author[G. P.  Curbera]{Guillermo P. Curbera}
\address{Facultad de Matem\'aticas \& IMUS,
Universidad de Sevilla, 
Calle Tarfia s/n,  Sevilla 41012, Spain}
\email{curbera@us.es}

\author[O. Delgado]{Olvido Delgado}
\address{Departamento de Matem\'{a}tica Aplicada II, 
Escuela T\'ecnica Superior de Ingenier\'{\i}a Inform\'atica,  
Universidad de Sevilla, 
 Avenida de la Reina Mercedes s/n,  Sevilla 41012, Spain}
\email{olvido@us.es}

\thanks{The second author acknowledges the support  of 
PID2024-155593NB-C21 (FEDER(EU) / Minis\-terio de Ciencia e Innovaci\'on-Agencia 
Estatal de Investigaci\'on),
IMUS-Mar\'{\i}a de Maeztu grant CEX2024-001517-M 
and FQM-262 (Junta de Andaluc\'{\i}­a).}

\thanks{The results of this paper were presented at the Tbilisi 
Analysis \& PDE Workshop 2026, held at Tbilisi, Georgia, in August 2026,
and at the XVI Annual International Conference of the 
Georgian Mathematical Union, held at Batumi, Georgia, in September 2026.}

\date{\today}


\begin{document}

\begin{abstract} 
We solve the inversion problem for the finite Hilbert transform  on $L^2(-1,1)$.
\end{abstract}

\maketitle


\section{Introduction}
\label{S1}

The finite Hilbert transform $T(f)$ of $f\in L^1:=L^1(-1,1) $ 
is the  principal value integral
\begin{equation*}
T(f)(x):=\frac{1}{\pi}\lim_{\varepsilon\to0^+} 
\left(\int_{-1}^{x-\varepsilon}+\int_{x+\varepsilon}^1\right) \frac{f(y)}{y-x}\,dy,
\end{equation*}
which exists for a.e.\ $x\in (-1,1)$ and is a measurable function, 
$T(f)\in L^0:=L^0(-1,1)$.
It arouse from applications (to Aerodynamics and Elasticity Theory) via the  solution 
to the so-called  \textit{airfoil  equation} 
\begin{equation}\label{1.1}
g(y)=\frac{1}{\pi}\, \mathrm{ p.v.}  \int_{-1}^{1}\frac{f(x)}{x-y}\,dx,
\quad \mathrm{a.e. }\; y\in (-1,1),
\end{equation}
where $g$ is given and $f$ is to be found; see  \cite{K},
\cite{l2.1}, \cite{T} for an
overview. More recently, a celebrated paper of Gel’fand and Graev, \cite{GG}, 
highlighting the role of the Hilbert transform in the inversion of the 
Radon transform, has induced  
applications to image reconstruction in Tomography; see 
\cite[\S1.5]{APS}, \cite{BKT}, for example.

Due to M. Riesz's theorem, the finite Hilbert transform operator  (FHT, in short) 
maps $L^p:=L^p(-1,1)  $ continuously into itself whenever $1 < p < \infty$.
The $L^p$ theory for the FHT on $(-1,1) $ is rather different 
than for the  Hilbert transform on $\R$ 
or its periodic version on $\T$. Namely,  $T\colon L^p \to L^p $
is a Fredholm operator for $1<p<2$ (with full range and 
one-dimensional kernel) and also for
$2<p<\infty$  (with one-codimensional range and injective).

For $1<p<\infty$ with $p\not=2$ the inversion of the 
FHT is a classical result. Denote
\begin{equation*}
w(x):=\sqrt{1-x^2},\quad -1<x<1.
\end{equation*}
For  $f\in L^1 $, the function $\widehat T(f)\in L^0 $ is 
defined pointwise a.e.\ in $(-1,1) $ by
\begin{equation}\label{1.2}
\widehat{T}(f):=\frac{-1}{w}\, 
T\big(w\,f\big),
\end{equation}
and for $f\in L^1 $ with  $f/w\in L^1$,  
the function $\widecheck T(f)\in L^0 $ is
defined pointwise a.e.\ in $(-1,1) $ by
\begin{equation}\label{1.3}
\wt(f) :=-w\,T\,\Big(\frac{f}{w}\Big).
\end{equation}

The inversion formula  for  $L^p$ with $1<p<2$
is given in terms of the operator $\widehat T$, and 
for   $L^p$ with $2<p<\infty$  in terms of the operator $\widecheck T$.

\begin{nonumbertheorem}[Inversion of the FHT for $p\not=2$]
The following inversion formulae hold.
\begin{itemize}
\item[(i)]  Let  $1< p < 2$. Given $g \in L^p $, a function 
$ f \in L^p $ is a solution of the airfoil equation \eqref{1.1}   if and only if
$$
f = \widehat{T}(g) + \frac{C}{w},
$$
for any  $C\in\C$.
\item[(ii)]   Let $2< p < \infty$.  Given $g\in L^p$, the airfoil 
equation \eqref{1.1} has a solution $f\in L^p$ if and 
only if $\displaystyle \int_{-1}^1\frac{g(y)}{w(y)}\,dy=0$. In this case
$$
f= \wt(g). 
$$
\end{itemize}
\end{nonumbertheorem}

The continuity of  $\widehat{T}$ on $L^p $ for $1<p<2$ and of 
$\wt$ on 
$L^p $ for $2<p<\infty$ follow from a result of Khvedelidze 
for $L^p $ spaces with power weights; see \cite[Theorem I.4.1]{GK}. 
In the case of the FHT the weights
are $w(x)$ and $1/w(x)$.

It was observed by S\"ohngen in 1954 that  the case  $p=2$ is different, \cite[\S3, p.44]{S}. 
The operator $T_2:=T\colon L^2 \to L^2 $ is injective  and  its adjoint equals  $-T_2$  
thus, it  is also injective. But, $T_2$ is not surjective:  the function
$f(x):= x/w(x)$, for $x \in(-1,1)  $, satisfies $T(f) =\mathbf{1} \in L^2$
 but, $f\in L^p \setminus L^2 $ for each $1< p < 2$ .   
This implies that $T(L^2)$, the range  of $T_2$, is 
a \textit{proper, dense}, linear subspace of $L^2 $. 
Hence, $T_2$  is not a Fredholm operator and its inverse $T_2^{-1}$ is 
an unbounded operator with dense domain $T(L^2)$.  
Khvedelidze's result is not applicable to the case of $L^2 $ 
because the weights  $w(x)$ and $1/w(x)$  
are not admissible.  The problem of
giving an inversion formula for $T_2$ and identifying 
its range $T(L^2)$ may arguably 
be  called \textit{S\"ohngen's problem}.

A thorough theoretical study of the inversion of the FHT on $L^2$ 
and of  the range $T(L^2 )$ 
was done in 1991 by Okada and Elliott in  \cite[\S3 and \S4]{l2.1}.
Theorem 3.2 of \cite{l2.1} gives a characterization of the range space
$T(L^2)$ ``from above'', that is, via the larger spaces
$L^p $ for $1<p<2$ and by means of  the operator
$\widehat{T}$ in \eqref{1.2} which gives  the inversion in that case.
The result has the disadvantage,  since the operator $\widehat{T}$ is not injective,
that it depends on a term $C/w$, for some $C\in\C$.
Theorem 4.2 of \cite{l2.1} approaches the problem ``from below'', that is,  
via the smaller spaces $L^p $ for $2<p<\infty$
and by means of the operator
$\wt$  in \eqref{1.3} which gives  the inversion  in that case.
The range $T(L^2)$ and an inversion formula are studied. 
The disadvantage, in this case, comes
from the condition of integrability of
$g/w$ for $g$ to belong to $T(L^2)$
that is required. The authors exhibit an example  showing
that  integrability of
$g/w$ \textit{is not} a necessary condition, \cite[Proposition 4.9]{l2.1}.

In this paper we solve  S\"ohngen's problem by proving the following results:
an inversion formula for the FHT acting on $L^2$ 
(Theorem \ref{t3.1}) and a characterization of the range
space $T(L^2)$ (Theorem \ref{t4.2}). Moreover, we study  the maximal 
rearrangement invariant
space contained in $T(L^2)$ (Section \ref{S5}) and provide explicit
necessary and explicit sufficient conditions for a function $g\in L^2$
to belong to $T(L^2)$ (Theorem \ref{t6.1}).

The key point for all these results is the extension of the FHT to 
improperly Lebesgue integrable functions (Theorem \ref{t2.3}),
which allows to formulate and prove the above
theorems using an extended version of the operator $\wt$
defined in \eqref{1.3} (Definition \ref{d2.5}).

\bigskip
\section{The extended finite Hilbert transform}
\label{S2}

Recall that a  measurable function $f\colon (-1,1)\to\C$ is said to 
be  \textit{improperly Lebesgue integrable} on $(-1,1) $ if,
for every  $-1<a<b<1$,
the function $f\chi_{[a,b]}$ is Lebesgue integrable and there exists
\begin{equation*}
\lim_{a\to -1^+\atop b\to 1^-} \int_a^b f(y)\,dy.
\end{equation*}
Obviously,
Lebesgue integrable functions on $(-1,1)$ are improperly Lebesgue integrable.
The situation can  be viewed in the framework of nets. 
Consider the set $\Sigma:=\{[a,b]: -1<a<b<1\}$ directed 
upwards by inclusion: $[a,b]\le [c,d]$ when $[a,b]\subseteq [c,d]$. 
For a measurable function $f\colon (-1,1)\to\C$, the 
net $\big\{f\chi_{[a,b]}\big\}_{[a,b]\in\Sigma}$ converges 
to $f$ in $L^0$, briefly $f\chi_{[a,b]}\xrightarrow{\Sigma} f$. 
Then, $f$ is improperly Lebesgue integrable on $(-1,1)$ 
if  the net
$$
\bigg\{\int f\chi_{[a,b]}(y)\,dy\bigg\}_{[a,b]\in\Sigma}
$$
is convergent in $\C$. We will denote this situation by writing
$$
\lim_{\Sigma}\int_a^b f(y)\,dy= \mathrm{i.}\int_{-1}^1f(y)\,dy.
$$
Note that if $f\in L^p$ for $1\le p<\infty$, we have 
$f\chi_{[a,b]}\xrightarrow{\Sigma} f$ with convergence in $L^p$, and so
$$
\lim_{\Sigma}\int_a^b f(y)\,dy=\int_{-1}^1f(y)\,dy.
$$


The idea for solving S\"ohngen's problem in $L^2$ comes from the 
combinations of the following 
results  by Okada and Elliott, \cite[Lemmas 4.3 and 4.6]{l2.1}.

\begin{lemma}\label{l2.1}
The following holds.
\begin{itemize}
\item[(i)]  For any $-1<a<1$, the function $T(\chi_{[a,1)}/w)$ belongs to 
$L^2$ and satisfies
\begin{equation*}
\Big\|T\Big(\frac{\chi_{[a,1)}}{w}\Big)\Big\|_2=\frac{4}{\pi} 
\bigg(\int_0^\infty\frac{y^2}{\sinh (2y)}\,dy\bigg)^{1/2}.
\end{equation*}
\item[(ii)] Let $f\in L^2 $. The function $T(f)/w$ 
is improperly Lebesgue integrable on $(-1,1) $  and satisfies
\begin{equation}\label{2.1}
\lim_{\Sigma} \int_a^b\frac{T(f)(y)}{w(y)}\,dy=0.
\end{equation}
\end{itemize}
\end{lemma}

\begin{remark}
(i) Noticeable features of  Lemma \ref{l2.1}(i)  are  that
the function $1/w$ does not belong to $L^2$,  that
the $L^2$-norm of $T(\chi_{[a,1)}/w)$ is independent of $a\in(-1,1)$,
and  that  $T(1/w)=0$; see  \cite[\S4.3 (7)]{T}.

(ii) Regarding Lemma \ref{l2.1}(ii),  if  $f\in L^2$ then $T(f)\in L^2$.
But, since $1/w$ does not belong
to $L^2$, the product $T(f)/w$ need not be an integrable function.
\end{remark}


As shown in the next result, the definition of the FHT 
can be extended beyond $L^1$ to functions 
that are improperly Lebesgue integrable  on $(-1,1)$.

\begin{theorem}\label{t2.3}
Let $f$ be an improperly Lebesgue integrable function on $(-1,1)$.
Then, for  a.e.\  $x\in (-1,1)$, the following limit exist 
\begin{equation}\label{2.2}
\lim_{\Sigma} T(f\chi_{[a,b]})(x)
=\lim_{\Sigma}\frac{1}{\pi}\mathrm{p.v.}  \int_a^b\frac{f(y)}{y-x}\,dy
\end{equation}
and defines a measurable function.
\end{theorem}

\begin{proof}
Let $a_k:=1-\frac1k$, for $k\ge2$. Since the function $f\chi_{[-a_k,a_k]}$ is 
integrable, for $k\ge2$, there exists a null set $N_k\subseteq(-1,1)$
such that 
\begin{equation}\label{2.3}
T(f\chi_{[-a_k,a_k]})(x)=\frac1\pi\text{p.v.}\int_{-a_n}^{a_k}\frac{f(y)}{y-x}\,dy
\end{equation}
exists for all $x\in(-1,1)\setminus N_k$. Set $N:=\cup_k N_k$; it is a null set.

Fix $x\in(-1,1)\setminus N$. Let $\gamma_x>0$ be such that
$I_x:=[x-\gamma_x,x+\gamma_x]\subseteq (-1,1)$.
Set  $\varphi_x(y):=1/(y-x)$ and
note that $|\varphi_x(y)|<\frac{1}{\gamma_x}$, for every $y\in (-1,1)\setminus I_x$.

Given any $[a,b]\subseteq(-1,1)$ such that $I_x \subseteq [a, b]$,
there exists $k\ge2$ for which $[a,b]\subseteq [-a_k,a_k]$. Write
$$
\text{p.v.}\int_{a}^{b}\frac{f(y)}{y-x}\,dy=
\text{p.v.}\int_{-a_k}^{a_k}\frac{f(y)}{y-x}\,dy-
\int_{-a_k}^{a}\frac{f(y)}{y-x}\,dy-
\int_{b}^{a_k}\frac{f(y)}{y-x}\,dy.
$$ 
Regarding the right-hand side of the above equality,  the first term  exist due to \eqref{2.3};
in the second term $f\chi_{[-a_k,a]}$ is integrable and $|\varphi_x(y)|<\frac{1}{\gamma_x}$;
a similar argument shows that the third term exists.
Hence, $T(f\chi_{[a,b]})(x)$ exists.

Given any $[c,d]\subseteq (-1,1)\setminus I_x$, we have  $x\not\in[c,d]$. Consider the function
$$
F(y):=\int_{c}^yf(t)\,dt,\quad y\in[c,d].
$$
Both,  $F$ and  $\varphi_x$ are absolutely continuous on $[c,d]$. Thus, 
integration by parts yields
$$
\int_c^d\varphi_x(y)F'(y)\,dy=\varphi_x(d)F(d)-\int_c^d\varphi_x'(y)F(y)\,dy,
$$
that is
\begin{equation}\label{2.4}
\int_c^d\frac{f(y)}{y-x}\,dy=\frac{1}{d-x}\int_c^df(t)\,dt
+\int_c^d\frac{1}{(y-x)^2}\int_c^yf(t)\,dt\,dy.
\end{equation}

Since  $f$ is  improperly Lebesgue integrable, given $\varepsilon>0$ 
there exists $0<\delta<1$ such that if $\,-1<a,a'<-1+\delta\,$ and $\,1-\delta<b,b'<1\,$ then
\begin{equation}\label{2.5}
\left|\,\int_{a'}^{b'}f(y)\,dy-\int_{a}^{b}f(y)\,dy\,\right|
<\frac{\gamma_x}{6}\,\varepsilon.
\end{equation}
We can choose $\delta$ satisfying additionally that 
$I_x\subseteq (-1+\delta,  1-\delta)$. 
It follows then from \eqref{2.5} for every 
interval $[c,d]$ satisfying $-1<c<d<-1+\delta\,$ (by taking $a=d$, $a'=c$ and $b=b'=1-\frac{\delta}{2}$) or satisfying $1-\delta<c<d<1\,$ (by taking $b=c$, $b'=d$ y $a=a'=-1+\frac{\delta}{2}$), that
\begin{equation}\label{2.6}
\left|\,\int_c^df(y)\,dy\,\right|<\frac{\gamma_x}{6}\,\varepsilon.
\end{equation}

From \eqref{2.4} and \eqref{2.6} we have
\begin{align}\label{2.37}
\left|\,\int_c^d\frac{f(y)}{y-x}\,dy\,\right| \nonumber
& 
\le\frac{1}{|d-x|}\left|\,\int_c^df(t)\,dt\,\right|
+\int_c^d\frac{1}{(y-x)^2}\left|\,\int_c^yf(t)\,dt\,\right|\,dy 
 \nonumber
\\ & < 
\frac{\gamma_x}{6}\varepsilon\frac{1}{|d-x|}
+\frac{\gamma_x}{6}\varepsilon\int_c^d\frac{dy}{(y-x)^2}
 \nonumber
 \\ & = 
\frac{\gamma_x}{6}\varepsilon\left(\frac{1}{|d-x|}-\frac{1}{d-x}+\frac{1}{c-x}\right)
 \nonumber
\\ & < \frac{\varepsilon}{2}.
\end{align}

For every choice $-1<a,a'<-1+\delta<1-\delta<b,b'<1$, 
let $c_1:=\min\{a,a'\}$, $d_1:=\max\{a,a'\}$, 
$c_2:=\min\{b,b'\}$ and $d_2:=\max\{b,b'\}$.  
Then, vía \eqref{2.37}, we conclude that
\begin{equation*} 
\left|\,\text{p.v.}\int_{a'}^{b'}\frac{f(y)}{y-x}\,dy
-\text{p.v.}\int_{a}^{b}\frac{f(y)}{y-x}\,dy\,\right|
\le
\left|\,\int_{c_1}^{d_1}\frac{f(y)}{y-x}\,dy\,\right|
+\left|\,\int_{c_2}^{d_2}\frac{f(y)}{y-x}\,dy\,\right|
<\varepsilon.
\end{equation*}
This establishes the Cauchy condition for  \eqref{2.2} 
and hence,  the existence of the claimed limit.


Measurability follows, once the limit in \eqref{2.2} exists, by
considering it as the limit of $\{T(f\chi_{[-a_k,a_k]})\}_{k\ge2}$, which is 
a sequence of measurable functions.
\end{proof}


\begin{definition}
Given an improperly Lebesgue integrable function $f$ on $(-1,1)$,
we define the \textit{extended finite Hilbert transform} of $f$ on $(-1,1)$
as  the function in \eqref{2.2} of Theorem \ref{t2.3}. 
We write  this situation as
$$
\tx(f)(x):=\lim_{\Sigma} T(f\chi_{[a,b]})(x)
=\lim_{\Sigma}\frac{1}{\pi}\mathrm{p.v.}  \int_a^b\frac{f(y)}{y-x}\,dy,
$$ 
which is defined a.e.\ and is a measurable function. 
In the case when $f$ is integrable, we have 
$\tx(f)=T(f)$; both notations may be used.
That is, improper Lebesgue integrability of $f$
is to be understood when necessary.

Note, as shown in the proof of Theorem \ref{t2.3}, 
that once  $\tx(f)=\lim_{\Sigma} T(f\chi_{[a,b]})$ exists it can be realized 
as limit of a sequence, for example, $\tx(f)=\lim_{k\to\infty}T(f\chi_{[-a_k,a_k]})$.
\end{definition}

\begin{definition}\label{d2.5}
The definition of the operator $\wt$ in \eqref{1.3}
may be extended to measurable functions $f$ such that
$f/w $ is  improperly Lebesgue integrable    on $(-1,1)$ by setting
\begin{align*}
\wtx(f)(x)&:=-w(x)\tx\Big(\frac{f}{w}\Big)(x)=
\lim_{\Sigma} \wt(f\chi_{[a,b]})(x)
\\ & =
-w(x)\lim_{\Sigma} \frac{1}{\pi}
\left(\mathrm{p.v.}\int_a^b\frac{f(y)}{w(y)(y-x)}\,dy\right),
\end{align*}
which, due to Theorem \ref{t2.3},  exists for a.e.\ $x\in(-1,1)$
and is a measurable function. In the case when $f/w$ is integrable 
we have $\wtx(f)=\wt(f)$;
both notations may be used.

In a similar way, the definition of the operator $\widehat{T}$ in \eqref{1.2}
may be extended to improperly Lebesgue integrable functions $f$ 
on $(-1,1)$ by setting $\widehat{T}_{\text{ex}}:=(-1/w)\tx(wf)$.
\end{definition}


\section{An inversion formula}
\label{S3}

In this section we solve the airfoil equation \eqref{1.1} on $L^2 $
by giving an inversion formula for the FHT on $L^2 $.


\begin{theorem}\label{t3.1}
Let $g\in T(L^2)$. Then $g=T(f)$ for a function $f\in L^2$ 
which is uniquely determined by
$f(x):=\wtx(g)(x)$, for a.e.\ $x\in (-1,1)$.
\end{theorem}


\begin{proof}
Note that $T$ is injective on $L^2$ since $T(f)=0$ precisely when
$f=c/w$, for some $c\in \C$ (see \cite[\S4.3 (14)]{T}), and $1/w\not\in L^2$.
So, there exists a unique  $f\in L^2 $ such that $g=T(f)$.


Since $f\in L^2$, from Lemma \ref{l2.1}(ii) we have that 
$g/w=T(f)/w$ is improperly Lebesgue integrable on $(-1,1)$.
Then, Theorem \ref{t2.3} implies that the limit 
$\lim_{\Sigma}T(g\chi_{[a,b]}/w)$ exists a.e.\ and 
defines a measurable function $\tx(g/w)$. 
In fact, for  $a_k=1-\frac{1}{k}$ with $k\ge2$, we have 
$\tx(g/w)=\lim_{k\to\infty}T\big(g\chi_{[-a_k,a_k]}/w\big)$ a.e.
Since  $(-1,1)$ has finite measure, a.e.\ convergence for 
sequences of functions implies convergence in measure. So, 
\begin{equation}\label{3.1}
T\Big(\frac{g\chi_{[-a_k,a_k]}}{w}\Big)
\rkk \tx\Big(\frac{g}{w}\Big),  \quad\text{in measure.}
\end{equation}

The following Poincar\'e-Bertrand formula
$$
T\big(\phi_1T(\phi_2)+\phi_2T(\phi_1)\big)
=T(\phi_1)T(\phi_2)-\phi_1\phi_2,\quad \text{a.e.},
$$
is valid for $\phi_1\in L^p$ and $\phi_2\in L^{p'} $,
with $1<p<\infty$ and $\frac1p+\frac{1}{p'}=1$; 
see, for example, \cite[(11.52)]{K} or  \cite[\S2]{l2.1}.
We  apply  this formula
to $\phi_1=f$ and  $\phi_2=\chi_{[-a_k,a_k]}/w$;
note that both functions belong to $L^2 $. Then
$$
T\Big(fT\Big(\frac{\chi_{[-a_k,a_k]}}{w}\Big)+\frac{\chi_{[-a_k,a_k]}}{w}g\Big)
=gT\Big(\frac{\chi_{[-a_k,a_k]}}{w}\Big)-f\frac{\chi_{[-a_k,a_k]}}{w},\quad \text{a.e.}, 
$$
which we write as 
\begin{equation}\label{3.2}
T\Big(\frac{g\chi_{[-a_k,a_k]}}{w}\Big)
=gT\Big(\frac{\chi_{[-a_k,a_k]}}{w}\Big)-f\frac{\chi_{[-a_k,a_k]}}{w}
-T\Big(fT\Big(\frac{\chi_{[-a_k,a_k]}}{w}\Big)\Big)
,\quad \text{a.e.}
\end{equation}

We study the behavior  as $k\to\infty$ of each of the three terms in  the right-hand side 
of \eqref{3.2}.

Let $1<p<2$. Note that $1/w\in L^p$ and 
$\frac{\chi_{[-a_k,a_k]}}{w}\rk\frac{1}{w}$ in $L^p$. 
In particular, $\frac{\chi_{[-a_k,a_k]}}{w}\rk\frac{1}{w}$ in measure, 
as $L^p \subset L^0$ continuously. Since 
$(-1,1)$ has finite measure, it follows that
\begin{equation}\label{3.3}
f\frac{\chi_{[-a_k,a_k]}}{w}\rkk f\frac{1}{w} \quad\text{in measure.}
\end{equation}

The convergence of $\frac{\chi_{[-a_k,a_k]}}{w}\rk\frac{1}{w}$ in $L^{p}$,
together with the 
continuity of $T\colon L^{p}\to L^{p}$, 
implies that  $T\big(\frac{\chi_{[-a_k,a_k]}}{w}\big)\rk T\big(\frac{1}{w}\big)$ in $L^{p}$. 
But, $T\big(\frac{1}{w}\big)=0$ 
a.e., so $T\big(\frac{\chi_{[-a_k,a_k]}}{w}\big)\rk0$  
in $L^{p}$ and therefore also in measure. 
Then
\begin{equation}\label{3.4}
gT\Big(\frac{\chi_{[-a_k,a_k]}}{w}\Big)\rkk0 \quad\text{in measure.}
\end{equation}


It remains to consider the third term in the right-hand side of \eqref{3.2}.
Let  $\mathcal{B}:=\big\{T\big(\frac{\chi_{[a,b]}}{w}\big):[a,b]\in\Sigma\big\}$.
It follows  from Lemma \ref{l2.1}(i)  that $\mathcal{B}$ is a  
bounded subset of $L^2$. 
Since  $f\in L^2$, the set 
$f\mathcal{B}:=\big\{fT\big(\frac{\chi_{[a,b]}}{w}\big):[a,b]\in\Sigma\big\}$ is 
bounded in $L^1$. 
Moreover, it has \textit{uniformly absolutely continuous integrals};
see, for example, \cite[\S4.5]{B}.  To verify this let 
$A$ be a measurable subset of $(-1,1)$. 
From Lemma \ref{l2.1}(i) we have, for all $[a,b]\in\Sigma$, 
\begin{align*}
\int_A \Big|f(x)T\Big(\frac{\chi_{[a,b]}}{w}\Big)(x)\Big|\,dx
& \le
\|f\chi_A\|_{2} \Big\|T\Big(\frac{\chi_{[a,b]}}{w}\Big)\Big\|_2
\\ & \le \|f\chi_A\|_{2} \; \frac{8}{\pi} 
\bigg(\int_0^\infty\frac{y^2}{\sinh (2y)}\,dy\bigg)^{1/2},
\end{align*}
which goes to zero as $m(A)\to0$ 
(for $m$ denoting Lebesgue measure on $(-1,1)$).  
Next, we show that  
$fT\big(\frac{\chi_{[a,b]}}{w}\big)\rk0$ in $L^1$.
Let $\varepsilon >0$. For each $k\ge2$ consider the set
$$
A_{k,\varepsilon}:=\Big\{x\in(-1,1): 
\Big|f(x)T\Big(\frac{\chi_{[-a_k,a_k]}}{w}\Big)(x)\Big|>\varepsilon\Big\}.
$$
Then
\begin{align}\label{3.5}
\Big\|fT\Big(\frac{\chi_{[-a_k,a_k]}}{w}\Big)\Big\|_1 \nonumber
&=
\int_{A^{\text{c}}_{k,\varepsilon}}
\Big|f(x)T\Big(\frac{\chi_{[-a_k,a_k]}}{w}\Big)(x)\Big|\,dx
\\ &\qquad  +\int_{A_{k,\varepsilon}} 
\Big|f(x)T\Big(\frac{\chi_{[-a_k,a_k]}}{w}\Big)(x)\Big|\,dx
\nonumber
\\ & \le
2\varepsilon+\int_{A_{k,\varepsilon}} 
\Big|f(x)T\Big(\frac{\chi_{[-a_k,a_k]}}{w}\Big)(x)\Big|\,dx.
\end{align}
Since $f\mathcal{B}$  has uniformly absolutely continuous integrals 
there exists $\delta>0$ such that
$m(A)<\delta$ implies that 
\begin{equation}\label{3.6}
\int_{A} \Big|(x)\Big(\frac{\chi_{[-a_k,a_k]}}{w}\Big)(x)\Big|\,dx<\varepsilon,
\end{equation}
for all $k\ge2$.  As in \eqref{3.4},  we have that 
$fT\Big(\frac{\chi_{[-a_k,a_k]}}{w}\Big)\rk 0$ in measure.
It follows that 
there exists $k_0\ge2$ such that
$m(A_{k,\varepsilon})<\delta$ for all $k\ge k_0$.
This, together with \eqref{3.5} and \eqref{3.6}, implies that  
$fT\big(\frac{\chi_{[-a_k,a_k]}}{w}\big)\rk0$ in $L^1$.
Since, due to Kolmogorov's theorem,
$T$  maps  $L^1$ into $L^0$ boundedly (\cite[Theorem III.4.9(b)]{BS}),
we have
\begin{equation}\label{3.7}
T\Big(fT\Big(\frac{\chi_{[-a_k,a_k]}}{w}\Big)\Big)\rkk0 \quad\text{in measure.}
\end{equation}

Taking the limit in measure when $k\to\infty$ in \eqref{3.2}, 
in view of \eqref{3.1}, \eqref{3.3}, \eqref{3.4} and \eqref{3.7}, 
we arrive at
\begin{equation*}
\tx\Big(\frac{g}{w}\Big)=-\frac{f}{w},
\end{equation*}
as measurable functions. Therefore
\begin{equation*}
f=-w\, \tx\Big(\frac{g}{w}\Big)=\wtx\big(g\big).
\end{equation*}
\end{proof}


\section{The range space $T(L^2)$}
\label{S4}

Theorem \ref{t4.2} below gives a characterization 
of the range space $T(L^2)$ in terms
of the extended $\wtx$ operator. 
For the proof we require to extend a formula by Tricomi,
relating $\widehat{T}(f)$ and $\widecheck{T}(f)$ 
for integrable functions,
\begin{equation}\label{4.1}
w(x)T\Big(\frac{f}{w}\Big)(x)
=\frac{1}{w(x)}\bigg(T(fw)(x)+\frac{x}{\pi}\int_{-1}^1\frac{f(y)}{w(y)}\,dy
+\frac{1}{\pi}\int_{-1}^1\frac{yf(y)}{w(y)}\,dy\bigg),
\end{equation}
see \cite[Lemma 4.1]{l2.1}, to improperly Lebesgue integrable functions.


\begin{proposition}\label{p4.1}
Let $f$ be a measurable function such that $f$ and $f/w$ 
are improperly Lebesgue integrable on $(-1,1)$. Then the functions
$w(x)f(x)$ and $(xf(x))/w(x)$ are also improperly Lebesgue integrable 
on $(-1,1)$ and satisfy
$$
w(x)\tx\Big(\frac{f}{w}\Big)(x)
=\frac{1}{w(x)}\bigg(\tx(fw)(x)+\frac{x}{\pi}\;\mathrm{ i.}\int_{-1}^1\frac{f(y)}{w(y)}\,dy
+\frac{1}{\pi}\;\mathrm{ i.}\int_{-1}^1\frac{yf(y)}{w(y)}\,dy\bigg).
$$
\end{proposition}


\begin{proof}
Note,   for $h$ an improperly Lebesgue integrable function on $(-1,1)$,
that $\phi h$ is improperly Lebesgue integrable on $(-1,1)$ whenever
$\phi$ is bounded on $(-1,1)$ and $\phi\in\mathcal{C}^1(-1,1)$ with $\phi'\in L^1$. 
Indeed, by using a similar technique as in the proof of Theorem \ref{t2.3}, 
for any $-1<a<b<1$ consider 
$$
F(y):=\int_{a}^yh(t)\,dt,\quad y\in[a,b].\bigskip
$$
Since $F$ and $\phi$ are absolutely continuous on $[a,b]$, 
integration by parts yields
$$
\int_a^b\phi(y)h(y)\,dy=\phi(b)\int_a^bh(t)\,dt-\int_a^b\phi'(y)\int_a^yh(t)\,dt\,dy.
$$

Set $C:=\sup_{-1<x<1}|\phi(x)|+\int_{-1}^1|\phi'(x)|\,dx$. 
Improperly  integrability of $h$ implies that
given $\varepsilon>0$ there exists $0<\delta<1$ such that 
for every $-1<a<b<-1+\delta\,$ or $1-\delta<a<b<1\,$ we have
$$
\left|\,\int_a^bh(y)\,dy\,\right|<\frac{\varepsilon}{C}\medskip
$$
Then 
\begin{align*}
\left|\,\int_a^b\phi(y)h(y)\,dy\,\right| 
& \le |\phi(b)|\left|\,\int_a^bh(t)\,dt\,\right|+\int_a^b|\phi'(y)|\left|\,\int_a^yh(t)\,dt\,\right|\,dy 
\\ & <
\frac{\varepsilon}{C}\,\left(\,|\phi(b)|+\int_a^b|\phi'(y)|\,dy\,\right)<\varepsilon.
\end{align*}

We apply the above for $\phi(x)=w(x)$ and $\phi(x)=x$,
which satisfy the required conditions on $\phi$, 
to deduce that $wf$ and $\frac{xf}{w}$ are improperly Lebesgue integrable on $(-1,1)$. 
Hence, the following  limits exist (using also Theorem \ref{t2.3})
\begin{align*}
\mathrm{i.}\int_{-1}^1\frac{yf(y)}{\omega(y)}\,dy
&=\lim_{\Sigma}\int_a^b\frac{yf(y)}{w(y)}\,dy ,
\\ 
\tx(wf)&=\lim_{\Sigma}T\big(wf\chi_{[a,b]}\big), 
\\
\tx\Big(\frac{f}{w}\Big)&=\lim_{\Sigma}T\Big(\frac{f\chi_{[a,b]}}{w}\Big).
\end{align*}

Let $1<a<b<1$, applying  Tricomi's formula \eqref{4.1}
with $f\chi_{[a,b]}$ in place of $f$ we have 
$$
w(x)T\Big(\frac{f\chi_{[a,b]}}{w}\Big)(x)=\frac{1}{w(x)}\left(T(wf\chi_{[a,b]})(x)+
\frac{x}{\pi}\int_a^b\frac{f(y)}{\omega(y)}\,dy
+\frac{1}{\pi}\int_a^b\frac{yf(y)}{\omega(y)}\,dy\right).
$$
Taking $\Sigma$-limit in the above formula proves the claim.
\end{proof}


\begin{theorem}\label{t4.2}
Let $g\in L^2 $. The function $g$ belongs to $T(L^2 )$ if and only if
the following conditions hold:
\begin{itemize}
\item[(i)] 
The function $g/w$ is improperly Lebesgue integrable on $(-1,1) $ and
$$
\lim_{\Sigma} \int_a^b\frac{g(y)}{w(y)}\,dy=0.
$$
\item[(ii)] The function 
$$
\wtx(g)(x)= \lim_{\Sigma} \wt(g\chi_{[a,b]})(x)
$$
is defined for a.e.\ $x\in(-1,1)$ and  belongs to $L^2$.
\end{itemize}
\end{theorem}


\begin{proof}
The necessity part follows from the result of Okada and  Elliott, Lemma \ref{l2.1}(ii).
Indeed, if $g\in T(L^2) $ then $g=T(f)$ for some $f\in L^2$.
Hence, $g/w=T(f)/w$ 
is improperly Lebesgue integrable on $(-1,1)$ and 
condition \eqref{2.1} holds,  which is precisely 
the condition in  (i).

To verify (ii), note that being $g/w$ 
improperly integrable on $(-1,1)$ 
by (i),
it follows from Theorem \ref{t2.3} that
$$
\tx\Big(\frac{g}{w}\Big)(x)=\lim_{\Sigma} 
T\Big(\frac{g\chi_{[a,b]}}{w}\Big)(x)
$$
exists  for a.e.\ $x\in(-1,1)$. Thus, the function $\wtx(g)$ 
is  well defined. 
Moreover, from Theorem \ref{t3.1} we have that 
 $\wtx(g)=f$, so   $\wtx(g)\in L^2$.

We now verify necessity. Conditions (i) and (ii) guarantee that the function
$f:=\wtx(g)$ is well defined 
and belongs to $L^2$. It remains to show that $T(f)=g$.

Since $g\in L^2$ satisfies that $g/w$ is improperly Lebesgue 
integrable on $(-1,1)$ and the $\Sigma$-limit in (i) holds, 
it follows from Proposition \ref{p4.1}  that
\begin{equation}\label{4.2}
\widehat{T}_{\mathrm{ex}}(g)-\wtx(g)
=\frac{k}{w},\quad 
\textnormal{for $\displaystyle 
k:=\frac{1}{\pi}\,\mathrm{i.}\int_{-1}^1\frac{yg(y)}{\omega(y)}\,dy$.}
\end{equation}
Note that
actually $\widehat{T}_{\mathrm{ex}}(g)=\widehat{T}(g)$.
Moreover, since $g\in L^p$, for $1<p<2$, we can apply part (i) 
of the Inversion Theorem
to deduce that
$T(\widehat{T}(g))=g$. Applying $T$ in \eqref{4.2} yields\medskip
$$
T(\widehat{T}(g))-T(\wtx(g))=0,
$$
as $T(1/w)=0$. Thus, is $g=T(\wtx(g))=T(f)$ concluding 
that $g\in T(L^2)$.
\end{proof}


\section{The rearrangement invariance and  $T(L^2)$}
\label{S5}

From Theorem \ref{t4.2} it follows that
\begin{equation}\label{5.1} 
T(L^2)=\Big\{g\in L^2: \wtx(g)\in L^2,\; \mathrm{i.} \int_{-1}^1\frac{g(y)}{w(y)}\,dy=0\Big\},
\end{equation}
where improper Lebesgue integrability  of $g/w$
is to be understood when necessary.
For $2<p<\infty$, part (ii) of the Inversion Theorem establishes
$$
T(L^p)=\Big\{g\in L^p: \int_{-1}^1\frac{g(y)}{w(y)}\,dy=0\Big\}.
$$
The following decomposition holds
$$
L^p=T(L^p)\oplus\langle \mathbf{1}\rangle
$$
where $\langle \mathbf{1}\rangle$ is the linear span of the constant function 1.
Moreover, $\wt:L^p\to L^p$ is an isomorphism from $T(L^p)$ into $L^p$,
and $\wt(L^p)=L^p$, since $\wt(\mathbf{1})=0$; 
see \cite[Proposition 2.6]{l2.1}. Note that
\begin{equation}\label{5.2} 
\Big\{g\in \bigcup_{p>2}L^p:\int_{-1}^1\frac{g(y)}{w(y)}\,dy=0\Big\}\subseteq T(L^2).
\end{equation}
%


The orthogonality condition in \eqref{5.1} has the effect that $T(L^2)$ 
\textit{is not a sublattice} of $L^2$. Indeed, for $0<a<1$,  
the function $x\chi_{(-a,a)}(x)$
belongs to $T(L^2)$ while  $x\chi_{(0,a)}(x)$ does not.
Hence, we will focus our attention on the condition $\wtx(g)\in L^2$
in \eqref{5.1}.  Denote by $[\wtx,L^2]$ the set of 
all functions $g\in L^2$ such that  $\wtx(g)\in L^2$.
Then, $[\wtx,L^2]=T(L^2)\oplus\langle\mathbf{1}\rangle$.


In order to improve \eqref{5.2} we study the behavior of  $\wtx$
on spaces $X$ which are ``close'' to $L^2$ in the sense
that they satisfy
$$
\bigcup_{p>2}L^p \subseteq X \subseteq \bigcap_{1\le p<2}L^p .
$$


We will consider spaces $X$ 
within the class of \textit{rearrangement invariant spaces} (r.i., in brief)
over $(-1,1)$; see \cite[Definition II.4.1]{BS}. This class contains the $L^p$
spaces, and is a natural class of domains for the FHT.
Indeed, a result of Boyd  (extending M. Riesz theorem) states, for $X$ a r.i.\ space, 
that $T_X:=T\colon X\to X$ if and only if $X$  has \textit{non-trivial Boyd indices}; 
see \cite[Definition III.5.12 and Theorem III.5.18]{BS}. 
Moreover, a classification of the fine spectra of $T_X$
in terms of the relative situation of $X$ with respect
the r.i.\ spaces $L^{2,1}$ and $L^{2,\infty}$ is available; 
see \cite[Proposition 5.1]{COR-am}.

Given a measurable function $f\colon(-1,1)\to\C$ its 
\textit{decreasing rearrangement} is the function  $f^*\colon [0,2]\to[0,\infty]$,
given by the  right continuous inverse of the distribution function of $f$, namely,
$\lambda\mapsto
m(\{x\in(-1,1): |f(x)|>\lambda\})$ for $\lambda\ge0$; 
see \cite[Definition II.1.5]{BS}.

For  $1\le p,q\le\infty$ and $\alpha\in\R$, the 
\textit{Lorentz-Zygmund space}  $L^{p,q}\text{(log}L\text{)}^{\alpha}$
consists on all measurable functions $f$ such that $\|f\|_{p,q,\alpha}<\infty$ where
$$
\|f\|_{p,q,\alpha}:=
\begin{cases}
& \displaystyle \|f\|_{p,q,\alpha}:=\bigg(\int_0^2\Big(t^{1/p}
\Big(\log\Big(\frac{2e}{t}\Big)\Big)^\alpha f^*(t)\Big)^q
\frac{dt}{t}\bigg)^{1/q},
\\ & \displaystyle
\|f\|_{p,\infty,\alpha}:=\sup_{0<t<2} \Big\{t^{1/p}
\Big(\log\Big(\frac{2e}{t}\Big)\Big)^\alpha f^*(t)\Big\};
\end{cases}
$$
see \cite[Definition IV.6.13]{BS}. In the case when $\alpha=0$, the space is denoted
by $L^{p,q}$ and called  \textit{Lorentz space}; see \cite[Definition IV.4.1]{BS}.
Note that $L^{p,p}=L^p$.

Our attention will be focused on the following r.i.\ spaces
\begin{align*}
L^{2,1}&=\Big\{f:
\|f\|_{2,1}=\int_0^2\frac{f^*(t)}{\sqrt{t}}\,dt<\infty\Big\},
\\ 
L^{2,\infty}&=\Big\{f:
\|f\|_{2,\infty}=\sup_{0<t<2} \sqrt{t} f^*(t)<\infty\Big\},
\\ 
L^{2,1}\text{(log}L\text{)}^{1/2}&=\Big\{f:
\|f\|_{2,1,\frac12}=\int_0^2\frac{f^*(t)}{\sqrt{t}}
\Big(\log\Big(\frac{2e}{t}\Big)\Big)^{1/2}\,dt<\infty\Big\}.
\end{align*}
The  following  containments   hold
$$
\bigcup_{p>2}L^p\subseteq L^{2,1}(\mathrm{log }L)^{1/2}\subseteq 
L^{2,1}\subseteq L^2\subseteq L^{2,\infty}
\subseteq\bigcap_{1\le p<2}L^p.
$$

The spaces $L^{2,1}$ and $L^{2,\infty}$  may play, a priori, an important 
role  when studying $\wt$ on $L^2$.  
Firstly, because $L^{2,1}$ and $L^{2,\infty}$ 
are, respectively, 
the smallest  and the largest r.i.\ spaces where the norm of a characteristic function
is the same (but for a constant) as in $L^2$, that is,  
$\|\chi_A\|_{2}=\|\chi_A\|_{2,\infty}=m(A)^{1/2}$
and $\|\chi_A\|_{2,1}=2m(A)^{1/2}$, for $A$ a measurable subset of $(-1,1)$.
Secondly, because $1/w\in L^{2,\infty}$. An thirdly, because $L^{2,1}$
is largest r.i.\ space $X$ with the property  that $g/w\in L^1$ for all $g\in  X$
(as $1/w\in L^{2,\infty}=(L^{2,1})^*$).
Note that $L^{2,1}$ is a norming subspace
of $(L^{2,\infty})^*$;  see \cite[Theorem I.2.9]{BS}.


Our first objective  is to
study the rearrangement invariant part of  the function space $[\wtx,L^2]$. 
This is, the set of all functions  $g\in [\wtx,L^2]$ such 
that $\wtx(h)\in L^2$ for every function $h$ which is equimeasurable with $g$
(that is, the distribution function of $h$ and  $g$ coincide, and hence their 
decreasing rearrangements, $h^*$ and $g^*$, also coincide).
We will denote this space by   $[\wtx,L^2]_{\text{ri}}$.

Note that $[\wtx,L^2]_{\textnormal{ri}}\subseteq L^{2,1}$. To see this,
let $g\in[\wtx,L^2]_{\textnormal{ri}}$. Define $h(x):=g^*(2(1-|x|))$ for $-1<x<1$.
Then $h$ is equimeasurable with $g$ and so $h^*=g^*$  and $h\in[\wtx,L^2]$. 
Since $h/w$ is improperly Lebesgue integrable and
$h\ge0$ we have  $h/w\in L^1$. Thus,
$$
\int_{-1}^1\left|\frac{h(x)}{w(x)}\right|\,dx
=\int_{-1}^1\frac{g^*\big(2(1-|x|)\big)}{w(x)}\,dx=
2\int_0^1\frac{g^*\big(2(1-x)\big)}{w(x)}\,dx
=2\int_0^2\frac{g^*(t)}{\sqrt{t(4-t)}}\,dt,
$$
which implies that $g\in L^{2,1}$.
Hence, $[\wtx,L^2]_{\textnormal{ri}}=[\wt,L^2]_{\textnormal{ri}}$, for
$$
[\wt,L^2]=\Big\{g\in L^2:\ \frac{g}{w}\in L^1  \ \, \textnormal{and} \ \, \wt(g)\in L^2\Big\}.
$$


We require in the sequel the following technical result.


\begin{proposition}\label{p5.1}
Let $g$ be a measurable function on $(-1,1)$ such that $g$ 
and $g/w$ are improperly Lebesgue integrable on $(-1,1)$. 
The following statements hold.
\begin{itemize}
\item[(i)] For a.e.\ $x\in (-1,1)$
\begin{equation}\label{5.3} 
(\tx+\wtx)(g)(x)=
\frac{-1}{\pi}\,\mathrm{i.}\int_{-1}^1
\left(\frac{x+y}{\sqrt{1-y^2}+\sqrt{1-x^2}}\right)
\frac{g(y)}{\sqrt{1-y^2}}\,dy.
\end{equation}
\item[(ii)] For every $f$  such that $f(\tx +\wtx)(g)$ 
is  integrable  we have 
\begin{equation}\label{5.4} 
\int_{-1}^1\big|f(x)(\tx+\wtx)(g)(x)\big|\,dx\le
\frac{8}{\pi}\int_0^2\frac{g^*(s)}{\sqrt{s}}
\int_0^2\frac{f^*(t)}{\sqrt{s}+\sqrt{t}}\,dt\,ds,
\end{equation}
where the right-hand side  can be infinite.
\end{itemize}
\end{proposition}

\begin{proof} 
(i) We follow a technique 
by Khvedelideze; see \cite[Lemma I.4.1]{GK}.  
Recall that $w(x)=\sqrt{1-x^2}$, for $x\in(-1,1)$.

Suppose first that  $g$ and  $g/w\in L^1$. 
Then $\tx(g)=T(g)$ and $\wtx(g)=\widecheck{T}(g)=-wT(g/w)$. 
For a.e.\ $x\in (-1,1)$ we have 
\begin{align*}
\pi(T +\widecheck{T})(g)(x)
&=
\mathrm{p.v.}\int_{-1}^1 \frac{g(y)}{y-x}\,dy-
w(x)\;\mathrm{p.v.}\int_{-1}^1 \frac{g(y)}{w(y)(y-x)}\,dy
\\[3mm] &=
\mathrm{p.v.}\int_{-1}^1 \frac{g(y)}{w(y)}\,\frac{w(y)-w(x)}{y-x}\,dy
=-\int_{-1}^1 \frac{g(y)}{w(y)}\,\frac{x+y}{w(y)+w(x)}\,dy.
\end{align*}
Thus, (i) holds.

Suppose now that $g$  and $g/w$ are improperly
Lebesgue integrable on $(-1,1)$. 
Denote $g_k:=g\chi_{[-a_k,a_k]}$,  for 
$a_k:=1-\frac{1}{k}$ with $k\ge2$. 
Since $g_k$ and  $g_k/w\in L^1$, we can apply \eqref{5.3} to 
$g_k$ and obtain a null set $N_k$ 
such that if $x\in (-1,1)\setminus N_k$ we have
\begin{equation}\label{5.5}
(T+\widecheck{T})(g_k)(x)= \frac{-1}{\pi}\int_{-1}^1
\left(\frac{x+y}{w(y)+w(x)}\right)\frac{g_k(y)}{w(y)}\,dy.
\end{equation}
From Theorem \ref{t2.3} there exist a null set $M$ 
such that $\tx(g)(x)=\lim_{k\to\infty}T(g_k)(x)$ and 
 $\tx(g/w)(x)=\lim_{k\to\infty}T(g_k/w)(x)$ exist for every 
$x\in (-1,1)\setminus M$. 
Set $N=M\cup(\cup_{k\ge2}N_k)$ and fix $x\in(-1,1)\setminus N$. 
Then 
$$
T(g_k)(x)-w(x)T\Big(\frac{g_k}{w}\Big)(x)\rkk 
\tx(g)(x)-w(x)\tx\Big(\frac{g}{w}\Big)(x),
$$
that is,
\begin{equation}\label{5.6}
(T+\widecheck{T})(g_k)(x)  \rkk (\tx+\wtx)(g)(x).
\end{equation}

On other hand, consider  
$\phi(y):=\frac{x+y}{w(y)+w(x)}$, for $y\in(-1,1)$. It 
is bounded and differentiable on $(-1,1)$, with continuous 
integrable derivative. Following the steps in the proof
of Proposition \ref{p4.1}, we have that $\phi(g/w)$ 
is improperly Lebesgue integrable on $(-1,1)$. Hence,
\begin{equation}\label{5.7}
\int_{-1}^1\left(\frac{x+y}{w(y)+w(x)}\right)\frac{g_k(y)}{w(y)}\,dy \, \rkk \
\mathrm{i.}\int_{-1}^1 \left(\frac{x+y}{w(y)+w(x)}\right)\frac{g(y)}{w(y)}\,dy.
\end{equation}

Then, \eqref{5.5},  \eqref{5.6},  and \eqref{5.7}, establish (i).

(ii) Suppose first that  $g$ and $g/w\in L^1$. From \eqref{5.3} we have
$$
\int_{-1}^1  \pi\big|f(x) (T+\wt)(g)(x)\big|\,dx 
\le
\int_{-1}^1 \int_{-1}^1 
\frac{|x+y| |f(x)g(y)|}{\sqrt{1-y^2}(\sqrt{1-y^2}+\sqrt{1-x^2})}\,dy\,dx .
$$
We split the integral over the square $(-1,1) \times (-1,1)$ 
along the four quadrants. 
We first bound the integral over the first quadrant.

Note, for $0<x,y<1$, that 
$$
\Big|\frac{x+y}{\sqrt{1-y^2}(\sqrt{1-y^2}+\sqrt{1-x^2})}\Big|\le 
\frac{2}{\sqrt{1-y}(\sqrt{1-y}+\sqrt{1-x})}.
$$
Then, 
\begin{align*}
I=\int_{0}^1 \int_{0}^1 &
\Big|\frac{|x+y| |f(x)g(y)|}{\sqrt{1-y^2}(\sqrt{1-y^2}+\sqrt{1-x^2})}\Big|\,dy\,dx 
\\ & \le 
2\int_{0}^1 \int_{0}^1 \frac{|f(x)g(y)|}{\sqrt{1-y}(\sqrt{1-y}+\sqrt{1-x})}
\,dy\,dx
\\ & =
2\int_{0}^1 \frac{|g(y)|}{\sqrt{1-y}}
\int_{0}^1 \frac{|f(x)|}{\sqrt{1-y}+\sqrt{1-x}}\,dx\,dy.
\end{align*}
Consider the inner integral. 
Applying a classical inequality for rearrangements 
(see  \cite[Theorem II.2.2]{BS}), 
we have, for each $y\in(0,1)$,
$$
\int_{0}^1 \frac{|f(x)|}{\sqrt{1-y}+\sqrt{1-x}}\,dx
\le \int_{0}^1 \frac{f^*(t)}{\sqrt{1-y}+\sqrt{t}}\,dt.
$$
Hence,
$$
I\le 2\int_{0}^1 \frac{|g(y)|}{\sqrt{1-y}}
\int_{0}^1 \frac{f^*(t)}{\sqrt{1-y}+\sqrt{t}}\,dt\,dy.
$$
We apply again the same inequality for rearrangements, taking into 
account that the function
$$
y\in(0,1)\to\varphi(y):=\frac{1}{\sqrt{1-y}}\int_{0}^1 \frac{f^*(t)}{\sqrt{1-y}+\sqrt{t}}\,dt,
$$
is increasing, we have 
$$
\int_0^1|g(y)|\varphi(y)\,dy\le\int_0^1g^*(y)\varphi^*(y)\,dy=\int_0^1\frac{g^*(s)}{\sqrt{s}}\int_0^1\frac{f^*(t)}{\sqrt{s}+\sqrt{t}}\,dt\,ds.
$$
Hence,
$$
I\le 2 \int_{0}^1 \frac{g^*(s)}{\sqrt{s}}
\int_{0}^1\frac{f^*(t)}{\sqrt{s}+\sqrt{t}}\,dt\,ds
\le 2\int_{0}^2 \frac{g^*(s)}{\sqrt{s}}
\int_{0}^2\frac{f^*(t)}{\sqrt{s}+\sqrt{t}}\,dt\,ds.
$$

The symmetries of $w(x)$ and $w(y)$  on
$(-1,1)\times(-1,1)$ allow 
similar bounds  on the other quadrants. 
Thus, we conclude that
$$
\int_{-1}^1 \big|f(x) (T+\wt)(g)(x)\big|\,dx 
\le
\frac{8}{\pi}\int_{0}^2 \frac{g^*(s)}{\sqrt{s}}
\int_{0}^2\frac{f^*(t)}{\sqrt{s}+\sqrt{t}}\,dt\,ds.
$$

Suppose now that $g$  and $g/w$ are improperly
Lebesgue integrable on $(-1,1)$.  We apply
\eqref{5.4} to  $g_k$ and obtain
\begin{align*}
\int_{-1}^1\big|f(x)(T+\widecheck{T})(g_k)(x)\big|\,dx &\le
\frac{8}{\pi}\int_{0}^2 \frac{(g_k)^*(s)}{\sqrt{s}}
\int_{0}^2\frac{f^*(t)}{\sqrt{s}+\sqrt{t}}\,dt\,ds.
\\ &\le  \frac{8}{\pi}\int_{0}^2 \frac{g^*(s)}{\sqrt{s}}
\int_{0}^2\frac{f^*(t)}{\sqrt{s}+\sqrt{t}}\,dt\,ds,
\end{align*}
since $(g_k)^*(s)\le g^*(s)$. We can apply Fatou's lemma
to the above inequality since
$$
0\le\big|f(x)(T+\widecheck{T})(g_k)(x)\big|  
\rkk  \big|f(x)(\tx+\wtx)(g)(x)\big|, \quad 
\textnormal{a.e.}
$$
and thus (ii) holds.
\end{proof}


We first study the action of $\wt$ on $L^{2,1}$.
Recall that $\wtx(g)$ is defined for any measurable function $g$ 
such that $g/w$ is improperly Lebesgue integrable on $(-1,1)$. 
In the case when $g\in L^{2,1}$ it follows that $g/w\in L^1$ and 
so $\wtx(g)=\wt(g)$


\begin{proposition}\label{p5.2}
The following statements are valid.
\begin{itemize}
\item [(i)] The operator $\wt$ maps $L^{2,1}$ into $L^{2,\infty}$ boundedly. 
\item[(ii)] The range $\wt(L^{2,1})$ is not contained in $L^2$. 
\end{itemize}
\end{proposition}

\begin{proof}
(i) 
Let  $f,g\in L^{2,1}$. We apply formula \eqref{5.4}. Then
\begin{align*} 
\int_{-1}^1 |f(x) (T+\wt)g(x)|\,dx
& \le 
\frac{8}{\pi}\int_{0}^2 \frac{g^*(s)}{\sqrt{s}}
\int_{0}^2 \frac{f^*(t)}{\sqrt{s}+\sqrt{t}}\,dt\,ds
\\ & \le 
\frac{8}{\pi}\int_{0}^2 \frac{g^*(s)}{\sqrt{s}}
\int_{0}^2 \frac{f^*(t)}{\sqrt{t}}\,dt\,ds
\\ & = 
\frac{8}{\pi}\|g\|_{2,1}\|f\|_{2,1}.
\end{align*}

The above holds for all $f\in L^{2,1}$. This implies that 
$(T+\wt)(g)$ belongs to $L^{2,\infty}=(L^{2,1})^*$ and 
$\|(T+\wt)(g)\|_{2,\infty}\le (8/\pi)\|g\|_{2,1} $,
and so  $T+\wt\colon  L^{2,1} \to L^{2,\infty}$ boundedly. Since
$T\colon L^{2,1}\to L^{2,1}$ is bounded,  due to Boyd's theorem, and 
$L^{2,1}\subseteq L^{2,\infty}$, we conclude that 
$\wt\colon  L^{2,1} \to L^{2,\infty}$ boundedly.

(ii) Consider the function
$$
g(y):=\frac{1}{\sqrt{1-y}
\big(\log\big(\frac{e^4}{1-y}\big)\big)^{3/2}},\quad 0<y<1.
$$
It  is increasing and its decreasing rearrangement is 
$g^*(t)=g(1-t)$, for $0<t<1$ and $g^*(t)=0$ for $1<t<2$. 
So,  $g\in L^{2,1}$.

For every a.e.\ $x\in(0,1)$, via \eqref{5.3}, we have 
\begin{align*}
|\pi(T +\wt)(g)(x)|
&=
\int_{0}^1\left(\frac{x+y}{\sqrt{1-y^2}+\sqrt{1-x^2}}\right)
\frac{g(y)}{\sqrt{1-y^2}}\,dy
\\ & \ge
\frac{1}{4}\int_{0}^1\left(\frac{x+y}{\sqrt{1-y}+\sqrt{1-x}}\right)
\frac{g(y)}{\sqrt{1-y}}\,dy
\\ & \ge
\frac{1}{4}\int_{x}^1\left(\frac{x+y}{\sqrt{1-y}+\sqrt{1-x}}\right)
\frac{g(y)}{\sqrt{1-y}}\,dy
\\ & \ge
\frac{x}{4\sqrt{1-x}}\int_{x}^1
\frac{g(y)}{\sqrt{1-y}}\,dy,
\\ & =
\frac{x}{4\sqrt{1-x}}\int_{x}^1
\frac{1}{(1-y)\big(\log\big(\frac{e^4}{1-y}\big)\big)^{3/2}}\,dy
\\ & \ge
\frac{x}{4\sqrt{1-x}}
\Big(-2
\Big(\log\Big(\frac{e^4}{1-y}\Big)\Big)^{-1/2}\Big)\Big|_{y=x}^{y=1}
\\ & =
\frac{x}{2\sqrt{1-x}\big(\log\big(\frac{e^4}{1-x}\big)\big)^{1/2}}.
\end{align*}

This implies that $(T +\wt)(g)$ does not belong to $L^2$.
Due to Boyd's theorem $T(g)$ belongs to $L^{2,1}$. This, together
with $L^{2,1}\subsetneq L^2$,
implies that $\wt(g)$ does not belong to $L^2$.
\end{proof}


\begin{remark}
(i) A similar  proof as for part (ii) in Proposition \ref{p5.2}, 
applied to the functions
$$
g_\varepsilon(y):=\frac{1}{\sqrt{1-y}
\big(\log\big(\frac{e^4}{1-y}\big)\big)^{1+\varepsilon}},\quad 0<y<1,
$$ 
with  $0<\varepsilon<1$,  shows that 
$\wt(g_\varepsilon)$ does not belong 
to $L^{2,\infty,2\varepsilon}$. This shows, in a sense,
that  $\wt( L^{2,1})$ ``reaches'' all of $L^{2,\infty}$.

(ii) With a similar proof as for  part (i) of
Proposition \ref{p5.2}, the following mapping properties of
the operator $\wt$ can be established:
\begin{itemize}
\item[(a)]  $\wt\colon  L^{2,1}(\mathrm{log }L) \to L^{2,1}$   
is bounded. 
\item[(b)] 
$\wt\colon L^{2,1}(\mathrm{log }L)^{\alpha}\to L^{2,1}(\mathrm{log }L)^{\alpha-1}$,
for  $0<\alpha<1$, is bounded.
\end{itemize}
For containments between 
Lorentz-Zygmund spaces, see   \cite[Theorem 9.3]{BR}. 
\end{remark}


From Proposition \ref{p5.2} it follows that the r.i.\
spaces $X$ which $\wtx$  maps  into $L^2$
must satisfy  $X\subseteq L^{2,1}$.  Thus, for $g\in X$, the condition of
$g/w$ being integrable holds.
The smaller space $L^{2,1}\text{(log}L\text{)}^{1/2}$ 
comes into the scene.


\begin{theorem}\label{t5.4}
The following statements are valid.
\begin{itemize}
\item[(i)]     If $g\in L^{2,1}(\mathrm{log }L)^{1/2}$ then 
$\wt(g)\in L^2$.
\item[(ii)] If $g\in L^{2,1}$ is such that every function $h$ 
which is equimeasurable
with $g$ satisfies $\wt(h)\in L^2$, then
$g\in L^{2,1}(\mathrm{log }L)^{\beta}$,
for every $0<\beta<1/2$.
\end{itemize}
\end{theorem}


\begin{proof}
(i) Let $g\in L^{2,1}(\text{log }L)^{1/2}$  and $f\in (L^{2})^*=L^{2}$. 
Note, since $L^{2,1}(\text{log }L)^{1/2}\subseteq L^{2,1}$,
that $g/w$ in integrable. We apply formula \eqref{5.4}. Then
\begin{align*} 
\int_{-1}^1 |f(x) (T+\wt)(g)(x)|\,dx
& \le 
\frac{8}{\pi}\int_{0}^2 \frac{g^*(s)}{\sqrt{s}}
\int_{0}^2\frac{f^*(t)}{\sqrt{s}+\sqrt{t}}\,dt\,ds
\\ & 
\le 
\frac{8}{\pi}\|f\|_{2} \int_{0}^2 \frac{g^*(s)}{\sqrt{s}}
\bigg(\int_{0}^2\frac{dt}{(\sqrt{s}+\sqrt{t})^2}\bigg)^{1/2} \,ds
\\ & \le
\frac{8}{\pi}\|f\|_{2} \int_{0}^2 \frac{g^*(s)}{\sqrt{s}}
\bigg(\int_{0}^2\frac{dt}{s+t}\bigg)^{1/2}\,ds
\\ & = 
\frac{8}{\pi}\|f\|_{2} \int_{0}^2 \frac{g^*(s)}{\sqrt{s}}
\Big(\log\Big(\frac{s+2}{s}\Big)\Big)^{1/2}\,ds 
\\ & \le 
\frac{8}{\pi}\|f\|_{2} \int_{0}^2 \frac{g^*(s)}{\sqrt{s}}
\Big(\log\Big(\frac{2e}{s}\Big)\Big)^{1/2}\,ds 
\\ & = 
\frac{8}{\pi}\|f\|_{2}\,  \|g\|_{2,1,\frac12}.
\end{align*}

The above bound implies that 
$(T+\wt)(g)$ belongs to $L^{2}$ and 
$\|(T+\wt)(g)\|_{2}\le \frac{8}{\pi}\|g\|_{2,1,\frac12} $.
So, $(T+\wt)$ maps $L^{2,1}\text{(log}L\text{)}^{1/2}$ into $L^{2}$
boundedly. From Boyd's  theorem, $T$ maps 
$L^{2,1}\text{(log}L\text{)}^{1/2}$ boundedly into itself. 
Since $L^{2,1}\text{(log}L\text{)}^{1/2}\subseteq L^{2}$ 
it follows that $T$ maps $L^{2,1}\text{(log}L\text{)}^{1/2}$ into $L^{2}$
boundedly.

(ii) Suppose that $g\in L^{2,1}$ satisfies that $\wt(h)\in L^2$ 
for every function $h$ which is equimeasurable with $g$. 
Our aim is to show in this case that  $g\in L^{2,1}(\mathrm{log }L)^{\beta}$,
for every $0<\beta<1/2$.

For $g^*\colon[0,2]\to[0,\infty]$  the decreasing rearrangement of $g$,
define $h$ on $(-1,1)$ by $h(x)=g^*(2(1-|x|))$, for $-1<x<1$.
The function $h$ is  symmetric about the origin, non-negative, 
decreasing on $(-1,0)$, increasing on $(0,1)$, 
equimeasurable with $g$ and so, 
$h^*=g^*$. Then,  $h\in L^{2,1}$, in particular,  $h/w\in L^1$.
Note that $h(1-x)=g^*(2x)$, for $0<x<1$.

We are assuming that $\wt(h)\in L^2$ and so,
 $(T+\wt)(h)\in L^2$. Then, for  $f\in L^2$,
via \eqref{5.3} we have
\begin{align*} 
\Vert f\Vert_2\Vert (T+\wt)(h)\Vert_2 & 
\ge\left|\int_{-1}^1f(x)(T+\wt)(h)(x)\,dx\right| 
\\ & =
\frac{1}{\pi}\left|\int_{-1}^1f(x)\int_{-1}^1
\frac{x+y}{w(x)+w(y)}\,\frac{h(y)}{w(y)}
\,dy\,dx\right|
\end{align*}
Since $h(-x)=h(x)$, it follows that
$$
\int_{-1}^0
\frac{x+y}{w(x)+w(y)}\,\frac{h(y)}{w(y)}\,dy=
\int_0^1
\frac{x-y}{w(x)+w(y)}\,\frac{h(y)}{w(y)}\,dy,
$$
and so
\begin{align*} 
\int_{-1}^1
\frac{x+y}{w(x)+w(y)}\,\frac{h(y)}{w(y)}
\,dy & =\int_0^1
\frac{x-y}{w(x)+w(y)}\,\frac{h(y)}{w(y)}\,dy+\int_{0}^1
\frac{x+y}{w(x)+w(y)}\,\frac{h(y)}{w(y)}\,dy \\
& =2\int_{0}^1
\frac{x}{w(x)+w(y)}\,\frac{h(y)}{w(y)}\,dy
\end{align*}

Hence
$$
\Vert f\Vert_2\Vert (T+\wt)(h)\Vert_2 \ge
\frac{2}{\pi}\left|\int_{-1}^1f(x)\int_0^1
\frac{x}{w(x)+w(y)}\,\frac{h(y)}{w(y)}
\,dy\,dx\right|
$$
We will consider a function $f\in L^2$ which is 
positive and supported on $(0,1)$. For such a function $f$, 
since $h$ is also positive, it follows that
\begin{align*}
\Vert f\Vert_2\Vert (T+\wt)(h)\Vert_2 
& \ge
\frac{2}{\pi}\int_0^1f(x)\int_0^1
\frac{x}{w(x)+w(y)}\,\frac{h(y)}{w(y)}\,dy\,dx 
\\ & =
\frac{2}{\pi}\int_0^1\frac{h(y)}{w(y)}\int_0^1
\frac{xf(x)}{w(x)+w(y)}\,dx\,dy
\end{align*}
Noting that $w(1-x)=\sqrt{x(2-x)}\le\sqrt{2x}$ for $0<x<1$, 
with the change of variables $x\mapsto 1-x$ 
and $y\mapsto 1-y$, we have that 
\begin{align}\label{5.8}
\Vert f\Vert_2\Vert (T+\wt)(h)\Vert_2 
& \ge
\frac{2}{\pi}\int_0^1\frac{h(y)}{w(y)}\int_0^1
\frac{xf(x)}{w(x)+w(y)}\,dx\,dy 
\nonumber 
\\ & =
\frac{2}{\pi}\int_0^1\frac{h(1-y)}{w(1-y)}\int_0^1
\frac{(1-x)f(1-x)}{w(1-x)+w(1-y)}\,dx\,dy 
\nonumber 
\\ & \ge
\frac{1}{\pi}\int_0^1\frac{h(1-y)}{\sqrt{y}}\int_0^1
\frac{(1-x)f(1-x)}{\sqrt{x}+\sqrt{y}}\,dx\,dy 
\nonumber 
\\ & \ge
\frac{1}{2\pi}\int_0^1\frac{h(1-y)}{\sqrt{y}}\int_0^{1/2}
\frac{f(1-x)}{\sqrt{x}+\sqrt{y}}\,dx\,dy.
\end{align}

For $1/2<\alpha<1$, let  $f_\alpha$ defined by
$$
f_\alpha(x)=
\frac{1}{\sqrt{1-x}\big(\log\big(\frac{e}{2(1-x)}\big)\big)^\alpha}, 
\quad 0<x<1.
$$
Then,  $f_\alpha\in L^2$
with $\|f_\alpha\|_2 = (2\alpha-1)^{-1/2}(\log(\frac{e}{2}))^{-\alpha+1/2}$. 
Moreover, whenever $0<y<1/2$, it follows that
\begin{align*}
\int_0^{1/2}
\frac{f_\alpha(1-x)}{\sqrt{x}+\sqrt{y}}\,dx 
& \ge
\int_y^{1/2} \frac{f_\alpha(1-x)}{\sqrt{x}+\sqrt{y}}\,dx 
\\ & \ge
\frac{1}{2}\int_y^{1/2}
\frac{f_\alpha(1-x)}{\sqrt{x}}\,dx 
\\ & =
\frac{1}{2}\int_y^{1/2}
\frac{1}{x\big(\log(\frac{e}{2x})\big)^\alpha}\,dx 
\\ & =
\frac{1}{2}\Big[-\frac{\big(\log(\frac{e}{2x})\big)^{1-\alpha}}{1-\alpha}\Big]_{x=y}^{x=1/2} 
\\ & =
\frac{1}{2(1-\alpha)}\Big[\Big(\log\Big(\frac{e}{2y}\Big)\Big)^{1-\alpha}-1\Big].
\end{align*}
From the last inequality and \eqref{5.8}, we obtain
\begin{align*}
\Vert f_\alpha\Vert_2\Vert (T+\wt)(h)\Vert_2 
& \ge
\frac{1}{4\pi(1-\alpha)}\int_0^{1/2}
\frac{h(1-y)}{\sqrt{y}}\Big[\Big(\log\Big(\frac{e}{2y}\Big)\Big)^{1-\alpha}-1\Big]\,dy 
\\ & =
\frac{1}{4\pi(1-\alpha)}\int_0^{1/2}
\frac{g^*(2y)}{\sqrt{y}}\Big[\Big(\log\Big(\frac{e}{2y}\Big)\Big)^{1-\alpha}-1\Big]\,dy 
\\ & =
\frac{1}{4\sqrt{2}\pi(1-\alpha)}
\int_0^1\frac{g^*(t)}{\sqrt{t}}\Big[\Big(\log\Big(\frac{e}{t}\Big)\Big)^{1-\alpha}-1\Big]\,dt.
\end{align*}
Note that 
$$
\big(\log(e/t)\big)^{1-\alpha}-1
\ge K\big(\log(e/t)\big)^{1-\alpha},
$$ 
for $0<t\le\frac{1}{2}$ and $K=1-(\log(2e)\big)^{\alpha-1}$. 
Then
\begin{align*}
\Vert f_\alpha\Vert_2\Vert (T+\wt)(h)\Vert_2 
& \ge
\frac{K}{4\sqrt{2}\pi(1-\alpha)}
\int_0^{1/2}\frac{g^*(t)}{\sqrt{t}}\Big(\log\Big(\frac{e}{t}\Big)\Big)^{1-\alpha}\,dt 
\\ & \ge 
\frac{K}{4\sqrt{2}\pi(1-\alpha)2^{1-\alpha}}
\int_0^{1/2}\frac{g^*(t)}{\sqrt{t}}\Big(\log\Big(\frac{2e}{t}\Big)\Big)^{1-\alpha}\,dt.
\end{align*}
Since the function 
$\varphi(t):=\frac{g^*(t)}{\sqrt{t}}\big(\log(2e/t)\big)^{1-\alpha}$ 
is decreasing we have that
$$
\int_{1/2}^2\varphi(t)\,dt\le\frac{3}{2}\varphi\Big(\frac{1}{2}\Big)
\le3\int_0^{1/2}\varphi(t)\,dt
$$
Therefore
\begin{align*}
\int_0^2\frac{g^*(t)}{\sqrt{t}}\Big(\log\Big(\frac{2e}{t}\Big)\Big)^{1-\alpha}\,dt 
& \le
4\int_0^{1/2}\frac{g^*(t)}{\sqrt{t}}\Big(\log\Big(\frac{2e}{t}\Big)\Big)^{1-\alpha}\,dt 
\\ & \le 
\frac{16\sqrt{2}\pi(1-\alpha)2^{1-\alpha}}{K}\Vert f_\alpha\Vert_2\Vert (T+\wt)(h)\Vert_2.
\end{align*}

The above expression being finite  implies, 
setting $\beta:=1-\alpha$ and for each 
$0<\beta<1/2$, that 
$$
\int_{0}^{2}\frac{g^*(t)}{\sqrt{t}}
\Big(\log\Big(\frac{2e}{t}\Big)\Big)^{\beta}\,dt<\infty.
$$
Hence, $g$ belongs to $L^{2,1}(\mathrm{log }L)^{\beta}$
for each $0<\beta<1/2$.
\end{proof}


\begin{remark}
(i)  Theorem \ref{t5.4} asserts that
$$
L^{2,1}(\mathrm{log }L)^{1/2}\subseteq 
[\wt,L^2]_{\text{ri}}\subseteq 
\bigcap_{0<\beta<1/2} L^{2,1}(\mathrm{log }L)^{\beta}.
$$

(ii) From Theorem \ref{t4.2}  and Theorem \ref{t5.4} the following refining of
\eqref{5.2} is derived
$$
\Big\{g\in L^{2,1}(\mathrm{log }L)^{1/2}:\int_{-1}^1\frac{g(x)}{w(x)}\,dx=0
\Big\}\subseteq T(L^2).
$$
\end{remark}


A consequence of Theorem \ref{t5.4} is that subsets of $L^2$  
larger than 
$\bigcap_{0<\beta<1/2} L^{2,1}(\mathrm{log }L)^{\beta}$
which $\wtx$ maps into $L^2$ 
will  necessarily \textit{lack rearrangement invariance}. This  implies 
that the singularities of the  functions 
in $[\wtx,L^2]$ not in $\bigcap_{0<\beta<1/2} L^{2,1}(\mathrm{log }L)^{\beta}$
cannot occur  ``anywhere'' on $(-1,1)$, they must be on the extreme points
of the interval.
This observation leads to the following corollary.


\begin{corollary}
Let $g\in L^2$ for which there exists $0<\delta<1$
such that  the function $g-g\chi_{(-\delta, \delta)}$
belongs to $L^{2,1}(\mathrm{log }L)^{1/2}$.
Then $\wt(g) \in L^{2}$.   
\end{corollary}

\begin{proof} 
Since $g\in L^2$ and  $\chi_{(-\delta, \delta)}/w$ 
is bounded, it follows that $g\chi_{(-\delta, \delta)}/w\in L^2$. 
So,  $T(g\chi_{(-\delta, \delta)}/w)\in L^2$. Hence,
$\wt(g\chi_{(-\delta, \delta)})
=-wT(g\chi_{(-\delta, \delta)}/w)\in L^2$.

Set $g_\delta:=g-g\chi_{(-\delta, \delta)}$.
By hypothesis $g_\delta\in L^{2,1}(\mathrm{log }L)^{1/2}$, so
Theorem \ref{t5.4} implies that $\wt(g_{\delta})\in L^2$.

Consequently, $\wt(g)
=\wt(g\chi_{(-\delta, \delta)})
+\wt(g_{\delta})$ belongs to $L^2$. 
\end{proof}


\section{Growth conditions for $T(L^2)$}
\label{S6}

Functions $g\in L^2$ satisfying $\wtx(g)\in L^2$
but $g\notin \bigcap_{0<\beta<1/2} L^{2,1}(\mathrm{log }L)^{\beta}$  have
singularities which grow faster than the rate allowed by the
$L^{2,1}(\mathrm{log }L)^{1/2}$ condition.
An example is the function
$$
g(x):=\frac{1}{\sqrt{|x|}(\log(e/|x|))^{3/4}},
\quad -1<x<1, x\not=0,
$$
which belongs to $L^2\setminus \bigcap_{0<\beta<1/2} 
L^{2,1}(\mathrm{log }L)^{\beta}$, but
(as will follow from Theorem \ref{t6.1} below)
which satisfies $g/w\in L^1$ and $\wt(g)\in L^2$. This behavior 
occurs because the singularities 
of $g$ and of $1/w$ do not couple.


\begin{theorem}\label{t6.1}
Let  $g\in L^{2}$. 
\begin{itemize}
\item[(i)]    
The function  $\wt(g)\in L^2$ whenever  $g$ satisfies
\begin{equation*}
\int_{-1}^1\frac{|g(y)|}{\sqrt{1-y^2}}
\Big(\log\Big(1+\frac{1}{1-y^2}\Big)\Big)^{1/2}\,dy<\infty.
\end{equation*}
\item[(ii)] 
If $g$ is non negative with $g/w\in L^1$ and satisfies
$\wt(g)\in L^2$, then
\begin{equation*}
\int_{-1}^1\frac{g(y)}{\sqrt{1-y^2}}
\Big(\log\Big(1+\frac{1}{1-y^2}\Big)\Big)^{\beta}
\,dy<\infty,
\end{equation*}
for every  $0<\beta<1/2$.
\end{itemize}
\end{theorem}


\begin{proof}
Recall that $w(y)=\sqrt{1-y^2}$ and denote
$$
\Psi(y):=\Big(\log\Big(1+\frac{1}{1-y^2}\Big)\Big)^{1/2},\quad -1<y<1.
$$

(i)
Suppose that $g\in L^2$  satisfies the stated condition. Note,
since $\Psi(y)\ge\sqrt{\log(2)}$, that $g/w\in L^1$.
Let $f\in L^2$. We use \eqref{5.3} to write
\begin{align*}
{\pi}\int_{-1}^1 \big|f(x)(T+\widecheck{T})(g)(x)\big|\,dx &=
\int_{-1}^1|f(x)|\left|\int_{-1}^1
\frac{g(y)}{w(y)}\,\frac{x+y}{w(x)+w(y)}\,dy\right|dx
\\[3mm] &\le
\int_{-1}^1|f(x)|\int_{-1}^1
\left|\frac{g(y)}{w(y)}\,\frac{x+y}{w(x)+w(y)}\right|dy\,dx
\\[3mm] &\le
2\int_{-1}^1 \frac{|g(y)|}{w(y)} \int_{-1}^1\frac{|f(x)|}{w(x)+w(y)}\,dx\,dy
\\[2mm] &\le
2\Vert f\Vert_2\int_{-1}^1 \frac{|g(y)|}{w(y)}
\left(\int_{-1}^1\frac{dx}{(w(x)+w(y))^2}\right)^{\frac{1}{2}}dy.
\end{align*}

For each $x,y\in(-1,1)$ we have
$$
\frac{1}{(w(x)+w(y))^2}\le\frac{1}{(\sqrt{1-|x|}+w(y))^2}\le \frac{1}{2-y^2-|x|}.
$$
Thus,
\begin{align*}
\int_{-1}^1\frac{dx}{(w(x)+w(y))^2}
& \le
\int_{-1}^1\frac{dx}{2-y^2-|x|}
\\ &=
2\int_0^1\frac{dx}{2-y^2-x}
\\ & =2\log\Big(\frac{2-y^2}{1-y^2}\Big)=2\Psi(y)^2.
\end{align*}
Consequently,\medskip
$$
\int_{-1}^1 \big|f(x) (T+\widecheck{T})(g)(x)\big|\,dx
\le
\frac{2\sqrt{2}}{\pi}\,\Vert f\Vert_2\int_{-1}^1\frac{|g(y)|}{w(y)}\,\Psi(y)\,dy.\bigskip
$$

Being the above bound finite by assumption, for all $f\in L^2$,
it follows  that $(T+\wt)(g)$ belongs to $L^{2}$. Since $T(g)\in L^2$,
we conclude that  $\wt(g)$ belongs to $L^{2}$.

\medskip

(ii) Suppose $g\in L^2$ is nonnegative with $g/w\in L^1$
and $\wt(g)\in L^2$. Then, $(T+\wt)(g)\in L^2$.
For each $f\in L^2$, via \eqref{5.3}, we have
\begin{align}\label{6.1}
\Vert f\Vert_2\,\Vert(T+\widecheck{T})(g)\Vert_2 & \ge
\left|\int_{-1}^1f(x)(T+\widecheck{T})(g)(x)\,dx\right|
\nonumber
\\ & =
\frac{1}{\pi}\,\left|\int_{-1}^1f(x)\int_{-1}^1\frac{g(y)}{w(y)}\,
\frac{x+y}{w(x)+w(y)}\,dy\,dx\right|.
\end{align}

Consider, for $1/2<\alpha<1$,  the function
$$
f_\alpha(x):
=\frac{1}{\sqrt{1-x^2}\big(\log\big(\frac{e^2}{1-x^2}\big)\big)^\alpha}
\quad 0<x<1,
$$
and $f_\alpha(x)=-f_\alpha(-x)$, for $-1<x<0$.
Then, 
$$
\int_{-1}^1|f_\alpha(x)|^2\,dx=
2\int_0^1|f_\alpha(x)|^2\,dx\le2\int_0^1\frac{dx}{(1-x)
\big(\log(\frac{e}{1-x})\big)^{2\alpha}}=\frac{2}{2\alpha-1},
$$
so $f_\alpha\in L^2$ with
$\|f_\alpha\|_2 \le \sqrt{2}(2\alpha-1)^{-1/2}$.


Note, since $f_\alpha$ is an odd function, that
\begin{align*}
\int_{-1}^0f_\alpha(x)\int_{-1}^1\frac{g(y)}{w(y)}\,\frac{x+y}{w(x)+w(y)}\,dy\,dx 
& = 
\int_{-1}^0-f_\alpha(-x)\int_{-1}^1\frac{g(y)}{w(y)}\,\frac{x+y}{w(x)+w(y)}\,dy\,dx
\\ & =
-\int_0^1f_\alpha(x)\int_{-1}^1\frac{g(y)}{w(y)}\,\frac{-x+y}{w(x)+w(y)}\,dy\,dx
\\ & =
\int_0^1f_\alpha(x)\int_{-1}^1\frac{g(y)}{w(y)}\,\frac{x-y}{w(x)+w(y)}\,dy\,dx.
\end{align*}
Since $g$ is non negative, we have 
\begin{align}\label{6.2}
\int_{-1}^1f_\alpha(x)\int_{-1}^1\frac{g(y)}{w(y)}\,\frac{x+y}{w(x)+w(y)}\,dy\,dx 
\nonumber
& =2\int_0^1f_\alpha(x)\int_{-1}^1\frac{g(y)}{w(y)}\,\frac{x}{w(x)+w(y)}\,dy\,dx
\\& =
2\int_{-1}^1\frac{g(y)}{w(y)}\int_0^1f_\alpha(x)\,\frac{x}{w(x)+w(y)}\,dx\,dy.
\end{align}

We can bound  from below the inner integral in \eqref{6.2}. 
Note that $w(y)\le w(x)$ for every $0<x\le|y|<1$. Then
\begin{align}\label{6.3}
\int_0^1f_\alpha(x)\,\frac{x}{w(x)+w(y)}\,dx
& =
\int_0^1\frac{1}{w(x)\big(\log\big(\frac{e^2}{1-x^2}\big)\big)^\alpha}\,
\frac{x}{w(x)+w(y)}\,dx 
\nonumber
\\ &\ge
\frac{1}{2}\int_{0}^{|y|}
\frac{x}{w(x)^2\big(\log\big(\frac{e^2}{1-x^2}\big)\big)^\alpha}\,dx 
\nonumber
\\ & =
\frac{1}{4(1-\alpha)}\,
\Big[\,\Big(\log\Big(\frac{e^2}{1-x^2}\Big)\Big)^{1-\alpha}\,\Big]_{x=0}^{x=|y|} 
\nonumber
\\& =
\frac{1}{4(1-\alpha)}\,\Big[\Big(\log\Big(\frac{e^2}
{1-y^2}\Big)\Big)^{1-\alpha}-2^{1-\alpha}\Big].
\end{align}

From \eqref{6.1}, \eqref{6.2} and \eqref{6.3} it follows that
$$
\Vert f_\alpha\Vert_2\,\Vert(T+\widecheck{T})(g)\Vert_2 
\ge
\frac{1}{2\pi(1-\alpha)}\int_{-1}^1\frac{g(y)}{w(y)}
\Big[\Big(\log\Big(\frac{e^2}{1-y^2}\Big)\Big)^{1-\alpha}-2^{1-\alpha}\Big]\,dy.
$$
Taking $\beta:=1-\alpha$, since 
$\log\big(1+\frac{1}{1-y^2}\big)\le\log\big(\frac{e^2}{1-y^2}\big)$ 
and $g/w\in L^1$, 
we have 
\begin{align*}
\int_{-1}^1\frac{g(y)}{w(y)}\,
\Big(\log\Big(1+\frac{1}{1-y^2}\Big)\Big)^\beta\,dy 
& \le\int_{-1}^1\frac{g(y)}{w(y)}\,\Big(\log\Big(\frac{e^2}{1-y^2}\Big)\Big)^{1-\alpha}dy
\\ & =
\int_{-1}^1\frac{g(y)}{w(y)}\,
\Big[\Big(\log\Big(\frac{e^2}{1-y^2}\Big)\Big)^{1-\alpha}-2^{1-\alpha}\Big]\,dy
\\ & \qquad
+2^{1-\alpha}\int_{-1}^1\frac{g(y)}{w(y)}\,dy
\\ & \le
2\pi(1-\alpha)\Vert f_\alpha\Vert_2\,
\Vert(T+\widecheck{T})(g)\Vert_2+2^{1-\alpha}\Big\Vert \frac{g}{w}\Big\Vert_1<\infty.
\end{align*}
Hence, (ii) is proved.
\end{proof}


\begin{remark}
The sufficient  condition in  Theorem \ref{t6.1}(i)
is equivalent  to the following one: 
there exists  $0<\delta<1$ such that 
$$
\int_{1-\delta<|y|<1}\frac{|g(y)|}{\sqrt{1-y^2}}
\Big(\log\Big(1+\frac{1}{1-y^2}\Big)\Big)^{1/2}\,dy<\infty,
$$
which stresses   the endpoint behavior of the condition. 
\end{remark}




\begin{thebibliography}{99}

\bibitem{APS}
R. Alaifari, L. B. Pierce, S. Steinerberger,
\textit{Lower bounds for the truncated Hilbert transform},
Rev. Mat. Iberoam. \textbf{32 }(2016),  23--56.

\bibitem{BR}
C. Bennett,   K. Rudnick, \textit{On Lorentz--Zygmund spaces},
Dissertationes Math.  \textbf{175} (1980), 1--67.

\bibitem{BS} 
C. Bennett, R. Sharpley, 
\textit{Interpolation of Operators}, 
Academic Press,  Boston, 1988.

\bibitem{BKT}
M. Bertola, A. Katsevich, A. Tovbis,
\textit{Singular value decomposition of a finite Hilbert transform defined 
on several intervals and the interior problem of tomography: 
the Riemann-Hilbert problem approach},
Comm. Pure Appl. Math.   \textbf{69} (2016), 407--477. 

\bibitem{B} 
V. I. Bogachev, 
\textit{Measure Theory}, vol. I
Springer, Berlin, 2007.

\bibitem{COR-am}
G. P. Curbera, S. Okada, W. J. Ricker,
\textit{Fine spectra of the finite Hilbert transform in function spaces},
Adv.  Math. \textbf{380} (2021), 107597.

\bibitem{GG}
I. M. Gel'fand, M. I. Graev, 
\textit{Crofton's function and inversion formulas
in real integral geometry}, Funct. Anal. Appl. \textbf{25}  (1991), 1--5.

\bibitem{GK} 
I. Gohberg, N. Krupnik, 
\textit{One-Dimensional Linear Singular Integral Equations Vol. I. Introduction}, 
Operator Theory Advances and Applications \textbf{53}, Birkh\"auser,  Berlin, 1992.

\bibitem{K}  
F. W. King, \textit{Hilbert Transforms
Vol. I}, Cambridge University Press, Cambridge New York, 2009.

\bibitem{l2.1}
S. Okada, D. Elliott, \textit{The finite Hilbert transform in $\mathcal{L}^2$},
Math. Nachr. \textbf{153} (1991),  43--56.

\bibitem{S} 
H. S\"ohngen, \textit{Zur Theorie der endlichen Hilbert-Transformation}, 
Math. Z. \textbf{60} (1954),  31--51.

\bibitem{T}
F. G. Tricomi, \textit{Integral Equations}, 
Interscience, New York, 1957.

\end{thebibliography}
\end{document}